\documentclass{article}
\usepackage[a4paper,margin=1in]{geometry}

\usepackage{amsmath,amssymb,amsthm,mathtools}
\usepackage[dvipsnames]{xcolor}
\usepackage{graphicx,tikz,caption,enumitem,needspace}
\usepackage[style=alphabetic,maxalphanames=99]{biblatex}

\AtBeginBibliography{\setlength{\emergencystretch}{2em}}
\usepackage[hidelinks]{hyperref}
\hypersetup{pdftitle={Remarks on Stanley's conjecture for Macdonald polynomials},pdfauthor={Nikita Safonkin}}
\usepackage{microtype}

\newtheorem{theorem}{Theorem}
\newtheorem{corollary}[theorem]{Corollary}
\newtheorem{proposition}[theorem]{Proposition}
\newtheorem{lemma}[theorem]{Lemma}
\theoremstyle{definition}
\newtheorem{definition}[theorem]{Definition}
\theoremstyle{remark}
\newtheorem{remark}{Remark}

\newcommand{\Z}{\mathbb Z}
\newcommand{\Q}{\mathbb Q}
\newcommand{\sgn}{\operatorname{sgn}}

\definecolor{ink}{HTML}{163D52}
\definecolor{cool}{HTML}{C8E1EE}
\definecolor{warm}{HTML}{F7CC99}
\definecolor{hot}{HTML}{AD5316}

\title{Remarks on Stanley's conjecture for Macdonald polynomials}
\author{Nikita Safonkin\thanks{Friedrich Schiller University Jena, Inselplatz 5, 07743 Jena, Germany. Email address: \href{mailto:safonkin.nik@gmail.com}{\texttt{safonkin.nik@gmail.com}}}}
\date{}

\begin{document}
\maketitle

\begin{abstract}
If the Macdonald Littlewood--Richardson coefficient \(f_{\lambda,\mu}^{\nu}(q,t)\) is a product of factors \(1-q^i t^j\) and their inverses, where \(i,j\) are nonnegative integers with \(i+j>0\), then the ordinary Littlewood--Richardson coefficient \(c_{\lambda,\mu}^{\nu}\) is one, as follows by setting \(t=q\) and then \(q=0\).
Stanley's conjecture for Macdonald polynomials asserts the converse.
In this short note we announce an explicit product formula for \(f_{\lambda,\mu}^{\nu}(q,t)\) when \(c_{\lambda,\mu}^{\nu}=1\).
The formula implies the conjecture and is symmetric in \(\lambda\) and \(\mu\), reflecting the commutativity of the algebra of symmetric functions.
We also describe an involution that explains the interplay between our formula and the action of Macdonald's transposition automorphism \(\omega_{q,t}\), given by \(P_\lambda(q,t)\mapsto Q_{\lambda'}(t,q)\), where \(\lambda'\) denotes the transpose of the Young diagram \(\lambda\).
\end{abstract}

% !TeX root = main.tex

\section{Introduction}\label{sec:introduction}

Let \(c_{\lambda,\mu}^{\nu}\) denote the coefficient of the Schur function \(s_\nu\) in \(s_\lambda s_\mu\). By the Littlewood--Richardson rule, it is the number of semistandard tableaux of shape \(\nu/\lambda\) and content \(\mu\) satisfying the lattice word condition.

For a partition \(\rho\), let \(J_\rho^{(\alpha)}\) denote the integral form of the Jack symmetric function with parameter \(\alpha\). For a box \(s\in\rho\), write \(a=a_\rho(s)\) and \(l=l_\rho(s)\) for its arm and leg lengths. These are the numbers of boxes to the right of \(s\) in its row and below \(s\) in its column, respectively. The \emph{lower hook} at \(s\) is \(\alpha a+l+1\), and the \emph{upper hook} is \(\alpha(a+1)+l\).

In 1989 Stanley~\cite[Conjecture~8.5]{Stanley} conjectured that whenever \(c_{\lambda,\mu}^{\nu}=1\), the Jack scalar product \(\langle J_\lambda^{(\alpha)}J_\mu^{(\alpha)},J_\nu^{(\alpha)}\rangle_\alpha\) can be written as a product of \(|\nu|\) lower hooks and \(|\nu|\) upper hooks, with each box of the three diagrams \(\lambda,\mu,\nu\) contributing exactly one of its two hooks. He proved this when the entries in each column of the unique Littlewood--Richardson tableau form an initial segment of the positive integers~\cite[Proposition~8.6]{Stanley}. For other special cases, see Cai and Jing~\cite{CJ} and Alexandersson and Mickler~\cite{AM}.

The Macdonald analogue of Stanley's conjecture was studied by Naqvi~\cite{Naqvi} and by Matveev and Wei~\cite{MW}. It concerns the integral forms of the Macdonald symmetric functions and the Macdonald scalar product. For independent indeterminates \(q\) and \(t\), the two Jack hooks at \(s\in\rho\) are replaced by the \emph{lower hook factor} \(L_\rho(s)\) and the \emph{upper hook factor} \(U_\rho(s)\), given by
\begin{equation}\label{eq:factors}
             L_\rho(s)=1-q^at^{l+1},\qquad U_\rho(s)=1-q^{a+1}t^l.
\end{equation}
The Pieri formulas~\cite[Chapter~VI, \S6]{Mac} imply the Macdonald analogue if \(\lambda\) or \(\mu\) is a single row or column. For further special cases and related formulas, see~\cite{BF,CJ,Naqvi,BG,MW,Wei}.

On 22 December 2026, I became aware of Ryan Mickler's \href{https://github.com/ryanmickler/StanleyConjecture}{GitHub repository}~\cite{MicklerStanleyConjecture}, in which he reports a Lean proof of Stanley's Conjecture~8.5 and its Macdonald analogue. This prompted me to announce the results I had obtained independently.

\smallskip
\noindent\textbf{AI disclosure.} Both the product formula in Theorem~\ref{thm:boxes} and its proof emerged from extensive discussions with OpenAI's ChatGPT (GPT-6 Astra, GPT-6.2 Astra, and GPT-6.3 Astra). I also used ChatGPT in the preparation of this note. I take full responsibility for its contents.

\section{Main results}\label{sec:main-results}

Theorem~\ref{thm:boxes} below gives a product formula for the Macdonald--Littlewood--Richardson coefficients when \(c_{\lambda,\mu}^{\nu}=1\). The Macdonald analogue of Stanley's conjecture follows immediately.

The monic Macdonald symmetric functions \(P_\rho=P_\rho(q,t)\) form a basis of the algebra of symmetric functions over \(\Q(q,t)\). The \emph{Macdonald--Littlewood--Richardson coefficient} \(f_{\lambda,\mu}^{\nu}(q,t)\) is defined as the coefficient of \(P_\nu\) in the expansion
\[
 P_\lambda P_\mu=\sum_\nu f_{\lambda,\mu}^{\nu}(q,t)\,P_\nu.
\]
Thus the \(f_{\lambda,\mu}^{\nu}(q,t)\) are the structure constants for multiplication in the algebra of symmetric functions with respect to the Macdonald basis. Since \(P_\rho(q,q)\) is the Schur function \(s_\rho\), we have \(f_{\lambda,\mu}^{\nu}(q,q)=c_{\lambda,\mu}^{\nu}\).

For a box \(s\in\rho\) with arm length \(a\) and leg length \(l\), put
\begin{equation}\label{eq:hook}
                b_\rho(s)=b_\rho(s;q,t)=\frac{L_\rho(s)}{U_\rho(s)}=\frac{1-q^at^{l+1}}{1-q^{a+1}t^l}.
\end{equation}

Let \(\mathbb Y\) be the set of Young diagrams.
For \(\lambda,\mu,\nu\in\mathbb Y\), we write \(\lambda\sqcup\mu\sqcup\nu\) for the disjoint union of their sets of boxes.
For a box \(s=(i,j)\) and a set of boxes \(S\), write \(s'=(j,i)\) and \(S'=\{s':s\in S\}\) for their transposes.

In a Young diagram \(\rho\), the rows of length \(u\) and the columns of height \(v\) meet in the set
\[
 C_{u,v}(\rho)=\{(i,j)\in\rho:\rho_i=u,\ \rho'_j=v\}.
\]
The nonempty sets \(C_{u,v}(\rho)\) partition \(\rho\) into rectangles, which we call \emph{intersection rectangles}.
\par\smallskip\noindent\begin{minipage}{\linewidth}
\captionsetup{type=figure}
\centering
% !TeX root = ../main.tex
\begin{tikzpicture}[x=4.8mm,y=-4.8mm,draw=ink,every node/.style={font=\small,inner sep=0pt}]
  \fill[cool] (2,2) rectangle (5,5);
  \foreach \w [count=\i] in {7,7,5,5,5,2}{
    \node at (-.58,\i-.5) {\(\w\)};
    \foreach \j in {1,...,\w}
      \draw[ink!48,line width=.35pt] (\j-1,\i-1) rectangle (\j,\i);
  }
  \foreach \h [count=\j] in {6,6,5,5,5,2,2}
    \node at (\j-.5,-.55) {\(\h\)};
  \draw[line width=.95pt] (0,0)--(7,0)--(7,2)--(5,2)--(5,5)--(2,5)--(2,6)--(0,6)--cycle
     (0,2)--(5,2) (0,5)--(2,5) (2,0)--(2,5) (5,0)--(5,2);
\end{tikzpicture}%

\caption{The intersection rectangles of \(\rho=(7,7,5,5,5,2)\). The row lengths appear on the left and the column heights at the top. The shaded rectangle is \(C_{5,5}(\rho)=\{3,4,5\}\times\{3,4,5\}\).}\label{fig:rectangle-boundary}
\end{minipage}\par\medskip

\begingroup
\setlength{\abovedisplayskip}{7pt plus 2pt minus 4pt}
\setlength{\belowdisplayskip}{\abovedisplayskip}
% !TeX root = main.tex
\Needspace{8\baselineskip}
We now define two maps
\begin{equation}\label{eq:subsets}
\tau,\Sigma\colon
  \bigl\{(\lambda,\mu;\nu)\in\mathbb Y^3\mid c_{\lambda,\mu}^{\nu}=1\bigr\}
  \longrightarrow \bigl\{\text{finite subsets of }\Z_{>0}^2\bigr\}
\end{equation}
such that \(\tau(\lambda,\mu;\nu)\subseteq\lambda\) and \(\Sigma(\lambda,\mu;\nu)\subseteq\nu\).

Fix \(\lambda,\mu,\nu\in\mathbb Y\) with \(c_{\lambda,\mu}^{\nu}=1\). For a box \(s=(i,j)\) of any of the three diagrams \(\rho=\lambda,\mu,\nu\) put
\[
        \rho[s]=\bigl(\rho\setminus\{(\rho'_j,j)\}\bigr)\cup\{(i,\rho_i+1)\}.
\]
Thus the bottom box of column \(j\) moves just beyond the end of row \(i\). This operation already appears in~\cite{Haiman1998}.
The resulting set \(\rho[s]\) need not be a Young diagram.
\par\smallskip\noindent\begin{minipage}{\linewidth}
\captionsetup{type=figure}
\centering
\begin{tikzpicture}[x=5.2mm,y=-5.2mm]
\foreach \x in {0,9}{
\foreach \i/\r in {1/5,2/5,3/3,4/2}{\foreach \j in {1,...,\r}{
\ifnum\numexpr \x*100+\i*10+\j\relax=941\relax\else
\draw[ink,thin] (\x+\j-1,\i-1) rectangle +(1,1);\fi}}
\filldraw[fill=cool,draw=ink] (\x,1) rectangle +(1,1) node[midway] {$s$};}
\filldraw[fill=warm,draw=ink] (0,3) rectangle +(1,1);
\filldraw[fill=warm,draw=ink] (14,1) rectangle +(1,1);
\draw[ink,->,thick] (6,2)--(8,2);
\node at (2.5,4.7) {$\rho$};\node at (12,4.7) {$\rho[s]$};
\end{tikzpicture}
\caption{For \(\rho=(5,5,3,2)\) and the blue box \(s=(2,1)\), the orange box moves from \((4,1)\) to \((2,6)\).}\label{fig:matching-move}
\end{minipage}\par\medskip

Let \(D_1,D_2,D_3\) be finite subsets of \(\Z_{>0}^2\) of cardinalities \(|\lambda|,|\mu|,|\nu|\), respectively.
A \emph{matching} is a bijection \(\pi\colon D_1\sqcup D_2\to D_3\).
To define the sign of \(\pi\), we number the boxes of \(D_1\sqcup D_2\) and those of \(D_3\) separately from \(1\) to \(|\nu|\).
In each \(D_r\) we order the rows from top to bottom and the boxes in each row from left to right.
All boxes of \(D_1\) precede those of \(D_2\).
The sign of \(\pi\) is the sign of the resulting permutation of \(\{1,\ldots,|\nu|\}\).

For \(m\ge0\), let \(\mathcal S_m=(\Z_{\ge2}^2)^m/\mathfrak S_m\), where the symmetric group \(\mathfrak S_m\) permutes the \(m\) entries.
In other words, an element of \(\mathcal S_m\) is an \(m\)-tuple of pairs in \(\Z_{\ge2}^2\) considered up to permutation of the pairs.
For a matching \(\pi\) put
\[
 S_r(\pi)=\bigl[(u+\pi(u))_{u\in D_r}\bigr]\in\mathcal S_{|D_r|},\qquad r=1,2.
\]

For a function \(w\colon\mathcal S_{|\lambda|}\times\mathcal S_{|\mu|}\to\Q\) we put
\[
 M_w(D_1,D_2,D_3)=\sum_\pi\sgn(\pi)\,w\bigl(S_1(\pi),S_2(\pi)\bigr),
\]
where the sum is over all matchings.
We call \(w\) \emph{admissible} if, for all \(D_1,D_2,D_3\subseteq\Z_{>0}^2\) with \(|D_1|=|\lambda|\), \(|D_2|=|\mu|\), and \(|D_3|=|\nu|\), the sum \(M_w(D_1,D_2,D_3)\) is an integer and vanishes whenever
\[
 |D_1\setminus\lambda|+|D_2\setminus\mu|+|D_3\setminus\nu|\ne1.
\]
For each admissible \(w\), we define the integers
\[
\begin{aligned}
 m_{w,1}(s)&=M_w(\lambda[s],\mu,\nu) &&(s\in\lambda),\\
 m_{w,2}(s)&=M_w(\lambda,\mu[s],\nu) &&(s\in\mu),\\
 m_{w,3}(s)&=M_w(\lambda,\mu,\nu[s]) &&(s\in\nu).
\end{aligned}
\]
If \(\lambda\ne\mu\), we attach \(m_{w,1}(s)\) to each box \(s\) of \(\lambda\) and \(m_{w,2}(s)\) to each box \(s\) of \(\mu\).
If \(\lambda=\mu\), we attach \(m_{w,1}(s)+m_{w,2}(s)\) to \(s\) in the \(\lambda\)-summand of \(\lambda\sqcup\mu\) and \(m_{w,2}(s)\) to \(s\) in the \(\mu\)-summand.
In both cases we attach \(m_{w,3}(s)\) to each box \(s\) of \(\nu\).

\Needspace{9\baselineskip}
We need to order \(\lambda\) and \(\mu\). Put
\[
 A=\max_{\mathrm{lex}}\{(\lambda,\mu;\nu),(\mu',\lambda';\nu')\},\qquad
 B=\max_{\mathrm{lex}}\{(\mu,\lambda;\nu),(\lambda',\mu';\nu')\},
\]
where \(\max_{\mathrm{lex}}\) denotes the lexicographic maximum of the two triples, with partitions compared lexicographically by their row lengths.
We define the ordered pair \((\alpha,\beta)\) by
\[
 (\alpha,\beta)=
 \begin{cases}
  (\lambda,\mu) & \text{if } A<_{\mathrm{lex}}B \text{ or } (A=B \text{ and } \lambda\le_{\mathrm{lex}}\mu),\\
  (\mu,\lambda) & \text{if } A>_{\mathrm{lex}}B \text{ or } (A=B \text{ and } \lambda>_{\mathrm{lex}}\mu).
 \end{cases}
\]

For a diagram \(\rho\), put
\[
 \rho^{+}=\{(i,j)\in\rho:i<j\},\qquad
 \rho^{-}=\{(i,j)\in\rho:i\ge j\}.
\]
Thus \(\rho^{+}\) is the strict upper triangular part of \(\rho\) and \(\rho^{-}\) is its lower triangular part, including the diagonal.

We order the boxes of \(\lambda\sqcup\mu\sqcup\nu\) as follows.
\phantomsection\label{eq:matching-order}\[
\begin{aligned}
 &\alpha^{-}\prec\beta^{-}\prec\nu\prec\alpha^{+}\prec\beta^{+}
     &&\text{if } \lambda\ne\mu,\\
 &\lambda\prec\nu\prec\mu
     &&\text{if } \lambda=\mu.
\end{aligned}
\]
In each of the two lines, every box of a given set precedes all boxes of the sets to its right. Within each set, i.e., each of \(\alpha^{-},\beta^{-},\nu,\alpha^{+},\beta^{+}\) in the first line or \(\lambda,\nu,\mu\) in the second, we order the rows from bottom to top and the boxes in each row from left to right.

We mark a box \(s\in\lambda\sqcup\mu\sqcup\nu\) if there is an admissible \(w\) for which the entry at \(s\) is odd and the entry at every box preceding \(s\) in this order is even.

\begin{definition}\label{def:matching-maps}
We define the maps \(\tau\) and \(\Sigma\) in~\eqref{eq:subsets} by
\[
 \tau(\lambda,\mu;\nu)=\{s\in\lambda:s\text{ is unmarked}\},\qquad
 \Sigma(\lambda,\mu;\nu)=\{s\in\nu:s\text{ is marked}\}.
\]
\end{definition}

In Definition~\ref{def:matching-maps} we apply the marking rule to every box of \(\lambda\sqcup\mu\sqcup\nu\). Thus, when \(\lambda=\mu\), we mark boxes in both copies of \(\lambda\). We defined \(\tau(\lambda,\lambda;\nu)\) using the unmarked boxes in the first copy. The following lemma shows that we could equally well use the second.

\begin{lemma}\label{lem:equal-marks}
Suppose that \(c_{\lambda,\mu}^{\nu}=1\) and \(\lambda=\mu\). A box \(s\) is marked in the \(\lambda\)-summand of \(\lambda\sqcup\mu\) if and only if it is marked in the \(\mu\)-summand. Thus the unmarked boxes in each summand form the same subset \(\tau(\lambda,\lambda;\nu)\) of \(\lambda\).
\end{lemma}

\begin{remark}\label{rem:matching-domain}
The construction of \(\tau\) and \(\Sigma\) does not require the Littlewood--Richardson coefficient \(c_{\lambda,\mu}^{\nu}\) to be one. The same rule defines both maps for all \(\lambda,\mu,\nu\in\mathbb Y\) with \(|\lambda|+|\mu|=|\nu|\).
However, Lemma~\ref{lem:equal-marks} does not hold in this generality. A counterexample is provided by the triple \(\lambda=\mu=(5,4,3,2)\), \(\nu=(7,6,5,4,3,2,1)\), for which \(c_{\lambda,\mu}^{\nu}=56\). The box \((4,1)\) is marked only in the second copy of \(\lambda\).
\end{remark}

\Needspace{11\baselineskip}
The next proposition, which may be of independent interest, describes the combinatorial structure of the sets \(\tau(\lambda,\mu;\nu)\) and \(\Sigma(\lambda,\mu;\nu)\).

\begin{proposition}\label{prop:marked-rectangle}
For each intersection rectangle \(C\) of \(\lambda\), put \(A=C\cap\tau(\lambda,\mu;\nu)\).
\begin{itemize}[leftmargin=*,topsep=4pt,itemsep=2pt,parsep=0pt]
\item Both \(A\cap\lambda^{-}\) and \(A\cup(C\cap\lambda^{-})\) are Young diagrams justified at the lower left corner of \(C\).
In particular, if \(C\subseteq\lambda^{-}\) or \(C\subseteq\lambda^{+}\), then \(A\) itself is such a Young diagram.
\item If \(\lambda=\mu\), then for every intersection rectangle \(C\) of \(\lambda\), the set \(A\) is a Young diagram justified at the lower left corner of \(C\).
\end{itemize}
For every intersection rectangle \(C\) of \(\nu\), the set \(C\cap\Sigma(\lambda,\mu;\nu)\) is a Young diagram justified at the upper right corner of \(C\).
\end{proposition}

In other words, within either part of \(C\) cut out by \(i\ge j\) and \(i<j\), moving down or to the left from a selected box of \(\lambda\) leads to another selected box as long as one stays in that part.

\endgroup

\Needspace{13\baselineskip}
\begin{theorem}\label{thm:boxes}
For every \(\lambda,\mu,\nu\in\mathbb Y\) with \(c_{\lambda,\mu}^{\nu}=1\), the maps \(\tau\) and \(\Sigma\) of Definition~\ref{def:matching-maps} satisfy
\begin{equation}\label{eq:product}
 f_{\lambda,\mu}^{\nu}(q,t)=
 \frac{\displaystyle\prod_{s\in\Sigma(\lambda,\mu;\nu)} b_\nu(s)}
      {\displaystyle\prod_{s\in\tau(\lambda,\mu;\nu)} b_\lambda(s)
       \prod_{s\in\tau(\mu,\lambda;\nu)} b_\mu(s)}
\end{equation}
and
\begin{equation}\label{eq:counts}
 \Sigma(\lambda,\mu;\nu)=\Sigma(\mu,\lambda;\nu),\qquad
 |\Sigma(\lambda,\mu;\nu)|=|\tau(\lambda,\mu;\nu)|+|\tau(\mu,\lambda;\nu)|.
\end{equation}
\end{theorem}

\begin{remark}\label{rem:commutativity}
Since multiplication in the algebra of symmetric functions is commutative, one has
\[
 f_{\lambda,\mu}^{\nu}(q,t)=f_{\mu,\lambda}^{\nu}(q,t).
\]
Formula~\eqref{eq:product} exhibits this symmetry directly. Interchanging \(\lambda\) and \(\mu\) reverses the order of the two products in the denominator and, by~\eqref{eq:counts}, leaves the numerator unchanged.
\end{remark}

\Needspace{15\baselineskip}
Let us briefly mention a special case in which the maps \(\tau\) and \(\Sigma\) take a particularly simple form.
See also~\cite{SVW} and~\cite{BG}.

Let \(d_\rho\) be the number of diagonal boxes of a Young diagram \(\rho\). Write
\begin{equation}\label{eq:frobenius}
 F(\rho)=\{(\rho_k-k,\rho'_k-k):1\le k\le d_\rho\}
\end{equation}
for the set of its Frobenius coordinates, which are the pairs of arm and leg lengths of its diagonal boxes.

\begin{proposition}\label{prop:frobenius-union}
Suppose that
\begin{equation}\label{eq:frobenius-union}
 F(\nu)=F(\lambda)\sqcup F(\mu).
\end{equation}
Then \(c_{\lambda,\mu}^{\nu}=1\), and the maps \(\tau\) and \(\Sigma\) of Theorem~\ref{thm:boxes} satisfy
\[
 \tau(\lambda,\mu;\nu)=\lambda^{+},\qquad
 \Sigma(\lambda,\mu;\nu)=\nu^{+}.
\]
\end{proposition}

We now explain how the product formula~\eqref{eq:product} in Theorem~\ref{thm:boxes} reflects the action of Macdonald's automorphism \(\omega_{q,t}\).
Put \(B_\rho(q,t)=\prod_{s\in\rho}b_\rho(s;q,t)\). Recall from~\cite[Chapter~VI, (5.1)]{Mac} that \(\omega_{q,t}\) is the \(\Q(q,t)\)-algebra automorphism defined by
\[
 \omega_{q,t}\bigl(P_\rho(q,t)\bigr)=Q_{\rho'}(t,q)
    =\frac{P_{\rho'}(t,q)}{B_\rho(q,t)}.
\]
For arbitrary partitions \(\lambda,\mu,\nu\), we apply \(\omega_{q,t}\) to the expansion of \(P_\lambda(q,t)P_\mu(q,t)\). Comparing the coefficients of \(P_{\nu'}(t,q)\) gives
\begin{equation}\label{eq:dual}
 f_{\lambda,\mu}^{\nu}(q,t)
 = \frac{B_\nu(q,t)}{B_\lambda(q,t)B_\mu(q,t)}
       f_{\lambda',\mu'}^{\nu'}(t,q).
\end{equation}

We shall construct an involution that explains~\eqref{eq:dual} factor by factor when \(c_{\lambda,\mu}^{\nu}=1\).

Fix \(\lambda,\mu,\nu\in\mathbb Y\) with \(c_{\lambda,\mu}^{\nu}=1\). The automorphism \(s_\rho\mapsto s_{\rho'}\) of the algebra of symmetric functions gives \(c_{\lambda',\mu'}^{\nu'}=1\) as well.
Let \(\mathcal D\) be the disjoint union of the Young diagrams \(\lambda,\mu,\nu,\lambda',\mu',\nu'\), viewed as sets of boxes. Thus
\[
 \mathcal D=\lambda\sqcup\mu\sqcup\nu\sqcup\lambda'\sqcup\mu'\sqcup\nu',
 \qquad |\mathcal D|=4|\nu|.
\]
For a box \(s\in\rho\), let \(s'\) be its transpose in \(\rho'\).
Put
\[
 S_{\lambda,\mu}^{\nu}=\tau(\lambda,\mu;\nu)\sqcup\tau(\mu,\lambda;\nu)
              \sqcup\bigl(\nu\setminus\Sigma(\lambda,\mu;\nu)\bigr),\qquad
 (S_{\lambda,\mu}^{\nu})^c=(\lambda\sqcup\mu\sqcup\nu)\setminus S_{\lambda,\mu}^{\nu}.
\]
The sets \((S_{\lambda,\mu}^{\nu})^c\) and \((S_{\lambda',\mu'}^{\nu'})'\) both lie in \(\lambda\sqcup\mu\sqcup\nu\) and have cardinality \(|\nu|\) by~\eqref{eq:counts}.
We order the boxes in each set as follows.
\begin{itemize}[leftmargin=*,topsep=4pt,itemsep=2pt,parsep=0pt]
\item We order the boxes by increasing arm length and, for equal arm lengths, by increasing leg length.
\item For fixed arm and leg lengths, we first order the boxes in the intersection \((S_{\lambda,\mu}^{\nu})^c\cap(S_{\lambda',\mu'}^{\nu'})'\), then the remaining boxes of these lengths in the set being ordered.
\item In each of these two steps, we order the boxes from bottom to top in \(\lambda\), then in \(\nu\), then in \(\mu\).
\end{itemize}
Each row contains at most one box of a given arm length, so the order is well defined.
Denote the boxes of \((S_{\lambda,\mu}^{\nu})^c\) in this order by \(x_1,\ldots,x_{|\nu|}\) and those of \((S_{\lambda',\mu'}^{\nu'})'\) by \(y_1,\ldots,y_{|\nu|}\).

We now apply the same rules as above to the triple \((\lambda',\mu';\nu')\) instead of \((\lambda,\mu;\nu)\).
Denote the boxes of \((S_{\lambda',\mu'}^{\nu'})^c\) in this order by \(u_1,\ldots,u_{|\nu|}\) and those of \((S_{\lambda,\mu}^{\nu})'\) by \(v_1,\ldots,v_{|\nu|}\).

Each box of \(\lambda\sqcup\mu\sqcup\nu\) occurs exactly once among the \(x_k\) and \(v_k'\), and each box of \(\lambda'\sqcup\mu'\sqcup\nu'\) occurs exactly once among the \(u_k\) and \(y_k'\). Thus \(\mathcal D\) is partitioned into the \(2|\nu|\) pairs
\[
        \{x_k,y_k'\},\qquad \{u_k,v_k'\},\qquad 1\le k\le|\nu|.
\]

\begin{definition}\label{def:matching-iota}
The involution \(\iota\) on \(\mathcal D\) interchanges the two boxes in each of these pairs. That is,
\[
 \iota(x_k)=y_k',\quad \iota(y_k')=x_k,\qquad
 \iota(u_k)=v_k',\quad \iota(v_k')=u_k,\qquad 1\le k\le|\nu|.
\]
\end{definition}

\Needspace{10\baselineskip}
\begin{proposition}\label{prop:matching-iota}
For every \(\lambda,\mu,\nu\) with \(c_{\lambda,\mu}^{\nu}=1\), the involution \(\iota\) has the following properties. Here \(\rho\) ranges over \(\lambda,\mu,\nu\) and \(\sigma\) over \(\lambda',\mu',\nu'\).
\begin{enumerate}[label=\textup{(\alph*)},nosep]
\item \(\iota(S_{\lambda,\mu}^{\nu})=(S_{\lambda',\mu'}^{\nu'})^c\) and \(\iota((S_{\lambda,\mu}^{\nu})^c)=S_{\lambda',\mu'}^{\nu'}\).
\item If \(s\in\rho\) and \(\iota(s)\in\sigma\), then \(a_\sigma(\iota(s))=l_\rho(s)\) and \(l_\sigma(\iota(s))=a_\rho(s)\).
\item\label{it:iota-pointwise} For \(s\in\rho\), one has \(\iota(s)=s'\) if and only if exactly one of the conditions \(s\in S_{\lambda,\mu}^{\nu}\) and \(s'\in S_{\lambda',\mu'}^{\nu'}\) holds.
\item\label{it:iota-transposition} The involution \(\iota\) is ordinary transposition on \(\mathcal D\) if and only if
\[
 (S_{\lambda,\mu}^{\nu})^c=(S_{\lambda',\mu'}^{\nu'})'.
\]
In particular, \(\iota\) is ordinary transposition whenever \(\lambda=\mu\).
\end{enumerate}
\end{proposition}

\begin{remark}\label{rem:ordinary-transposition}
By Proposition~\ref{prop:matching-iota}\ref{it:iota-transposition}, the involution \(\iota\) is ordinary transposition on \(\mathcal D\) if and only if the following three identities hold.
\begin{equation}\label{eq:rectangle-transpose}
\begin{aligned}
 \tau(\lambda',\mu';\nu')&=\lambda'\setminus\tau(\lambda,\mu;\nu)',\\
 \tau(\mu',\lambda';\nu')&=\mu'\setminus\tau(\mu,\lambda;\nu)',\\
 \Sigma(\lambda',\mu';\nu')&=\nu'\setminus\Sigma(\lambda,\mu;\nu)'.
\end{aligned}
\end{equation}
In particular, these identities hold when \(\lambda=\mu\).
\end{remark}

\Needspace{5\baselineskip}
\begin{corollary}\label{cor:diagonal-transposition}
Suppose that \(c_{\lambda,\mu}^{\nu}=1\) and that for every diagonal box \(s\) of \(\lambda\) or \(\mu\), no other box in \(\lambda\sqcup\mu\sqcup\nu\) has the same arm length and the same leg length as \(s\). Then the identities~\eqref{eq:rectangle-transpose} hold.
\end{corollary}

\begin{remark}\label{rem:transposition}
When \(c_{\lambda,\mu}^{\nu}=1\), identity~\eqref{eq:dual} follows from Theorem~\ref{thm:boxes} and Proposition~\ref{prop:matching-iota} even if~\eqref{eq:rectangle-transpose} fails.
By Proposition~\ref{prop:matching-iota}\textup{(a)}, \(\iota\) maps \(S_{\lambda,\mu}^{\nu}\) bijectively onto \((S_{\lambda',\mu'}^{\nu'})^c\). By part~\textup{(b)}, it interchanges arm and leg lengths. Hence, one has
\[
 b_\sigma(\iota(s);t,q)=b_\rho(s;q,t)^{-1}
 \qquad\text{for }s\in\rho,\ \iota(s)\in\sigma.
\]
Dividing both sides of~\eqref{eq:product} by \(B_\nu(q,t)\) and reindexing the product by \(u=\iota(s)\), we obtain
\[
 \frac{f_{\lambda,\mu}^{\nu}(q,t)}{B_\nu(q,t)}
 =\prod_\rho\prod_{s\in\rho\cap S_{\lambda,\mu}^{\nu}} b_\rho(s;q,t)^{-1}
 =\prod_\sigma\prod_{u\in\sigma\setminus S_{\lambda',\mu'}^{\nu'}} b_\sigma(u;t,q)
 =B_{\lambda'}(t,q)B_{\mu'}(t,q)\,f_{\lambda',\mu'}^{\nu'}(t,q),
\]
where \(\rho\) runs through \(\lambda,\mu,\nu\) and \(\sigma\) through \(\lambda',\mu',\nu'\), with each copy counted separately.
For the last equality, apply~\eqref{eq:product} to the conjugate triple with \(q\) and \(t\) interchanged. The denominator cancels precisely the factors of \(B_{\lambda'}(t,q)B_{\mu'}(t,q)\) indexed by \(\tau(\lambda',\mu';\nu')\) and \(\tau(\mu',\lambda';\nu')\). The numerator supplies the factors indexed by \(\Sigma(\lambda',\mu';\nu')\).
Since \(B_{\rho'}(t,q)=B_\rho(q,t)^{-1}\), we obtain~\eqref{eq:dual}.
\end{remark}

\printbibliography
\end{document}